\documentclass[11pt,a4paper]{article}

\usepackage[utf8]{inputenc}
\usepackage[T1]{fontenc}
\usepackage{amsmath,amssymb,amsthm,amsfonts}
\usepackage{mathtools}
\usepackage{booktabs}
\usepackage{graphicx}
\usepackage[margin=2.5cm]{geometry}
\usepackage{hyperref}
\hypersetup{colorlinks=true,linkcolor=blue,citecolor=blue,urlcolor=blue}
\usepackage{wasysym}

\theoremstyle{definition}
\newtheorem{theorem}{Theorem}[section]
\newtheorem{proposition}[theorem]{Proposition}
\newtheorem{lemma}[theorem]{Lemma}
\newtheorem{corollary}[theorem]{Corollary}

\newtheorem{example}[theorem]{Example}
\newtheorem{remark}[theorem]{Remark}

\DeclareMathOperator{\Li}{Li}
\DeclareMathOperator{\Cl}{Cl}
\newcommand{\C}{\mathbb{C}}
\newcommand{\Q}{\mathbb{Q}}
\newcommand{\R}{\mathbb{R}}

\title{Single-Argument Complex Dilogarithm Evaluations and Non-Cyclotomic Quartic Units via Self-Inverse Transformations}

\author{Lauri Alha \\
\small Independent Researcher, Finland \\
\small \texttt{lare1962@gmail.com}}

\date{}

\begin{document}

\maketitle

\begin{abstract}
We continue our study of self-inverse functions by deriving exact single-argument evaluations of the dilogarithm $\Li_2(z)$ at isolated algebraic points satisfying $|z| \neq 1$. By placing the parameters of our five-term gemini identity on the unit circle with complex shape factors $a = e^{i\alpha}$, we isolate conjugate pairs $(z, \bar{z})$ along fixed radial rays. Combining these imaginary-part relations with Euler's reflection and duplication formulas gives complete closed-form evaluations of $\Li_2(z)$ without extraneous dilogarithm terms. We prove a classification theorem showing that intersections of our unit-circle transformation with Euler's duplication formula give a unique reciprocal-modulus dual pair of non-cyclotomic quartic algebraic units $(z_{\mathrm{ext}}, z_{\mathrm{int}})$ in the dihedral quartic field $F = \Q(\sqrt{-1 - 2\sqrt{2}})$ with Galois group $D_4$. Eliminating the common Clausen combination between these two evaluations gives a closed-form two-term quartic dilogarithm identity, and we show that the associated ideal tetrahedra in $\mathbb{H}^3$ represent the same class in the rational Bloch group $B(F) \otimes \Q$ (hence are rationally scissors congruent modulo torsion) with equal Bloch--Wigner hyperbolic volumes reducing to a pure two-term $\Cl_2$-combination. We also obtain a non-cyclotomic evaluation at an algebraic integer in $\Q(\sqrt{-7})$ and illustrate the method at higher constructible polygon angles.

\end{abstract}

\section{Introduction}

The dilogarithm function $\Li_2(z)$ is defined for $|z| \le 1$ by the power series
\begin{equation}
\Li_2(z) = \sum_{k=1}^{\infty} \frac{z^k}{k^2},
\end{equation}
and extended analytically to $\C \setminus [1, \infty)$ via the integral representation
\begin{equation}
\Li_2(z) = -\int_0^z \frac{\ln(1 - t)\,dt}{t}.
\end{equation}
For background on the dilogarithm and polylogarithm functions and their applications across number theory and hyperbolic geometry, we refer to the monographs by Zagier \cite{Zag_07} and Lewin \cite{Lewin1981}. New two-term and single-variable dilogarithm relations continue to appear in the recent literature \cite{Campbell202122,Campbell2025,Hak_25}. However, complete closed-form evaluations of $\Li_2(z)$ at isolated complex arguments outside the unit circle $|z| = 1$ remain quite rare, with classical examples mainly restricted to $z = \pm i$, $z = \frac{1 \pm i}{2}$, and cyclotomic points associated with regular polygons of $3, 4, 5, 6, 8, 10$, and $12$ sides.

In our previous paper \cite{Alha2025}, we introduced a family of self-inverse functions, termed gemini functions, defined in generalized form by
\begin{equation}
\gemini_{a}^{b}(x) = b\ln\left(\frac{1 + ae^{-\frac{x}{b}}}{1 - e^{-\frac{x}{b}}}\right),
\end{equation}
where $a$ is a shape factor and $b$ is a scale factor, noting that the superscript $b$ is omitted in the $b = 1$ case, with $\gemini_{a}(x) = \ln\left(\frac{1 + ae^{-x}}{1 - e^{-x}}\right)$ satisfying the self-inverse property $\gemini_{a}(\gemini_{a}(x)) = x$. Since the indefinite integral of $\gemini_{a}(x)$ is given by $\int \gemini_{a}(x)\,dx = \Li_2(-ae^{-x}) - \Li_2(e^{-x}) + C$, setting the integration limits $x_1 = \ln(x)$ and $x_2 = \ln\left(\frac{x + a}{x - 1}\right)$ in the area-balance relation $\int_{0}^{x_1}\gemini_{a}(t)\,dt - x_1 x_2 = \int_{x_2}^{\infty}\gemini_{a}(t)\,dt$ gives the five-term gemini identity
\begin{multline}\label{eq:gemini5}
\Li_2\left(-\frac{a}{x}\right) - \Li_2\left(\frac{1}{x}\right) + \frac{\pi^2}{6} - \Li_2(-a) - \ln(x)\ln\left(\frac{x + a}{x - 1}\right) \\
= -\Li_2\left(-a \cdot \frac{x - 1}{x + a}\right) + \Li_2\left(\frac{x - 1}{x + a}\right).
\end{multline}

In this paper, we use the complex parameters of \eqref{eq:gemini5} by placing both the variable $x = e^{i\theta}$ and the shape factor $a = e^{i\alpha}$ on the unit circle. Under suitable angular conditions, the right-hand side of \eqref{eq:gemini5} collapses into a conjugate pair $\Li_2(z) - \Li_2(\bar{z}) = 2i\,\operatorname{Im}\Li_2(z)$, while all three dilogarithms on the left-hand side remain on the unit circle and reduce directly to Clausen's function
\begin{equation}
\Cl_2(\varphi) = \operatorname{Im}\Li_2(e^{i\varphi}) = \sum_{k=1}^{\infty} \frac{\sin(k\varphi)}{k^2}.
\end{equation}
With the aid of Euler's reflection and duplication identities, we can determine the corresponding real parts as well. Rather than listing classical cyclotomic evaluations, we focus on how this complex parameterization isolates non-cyclotomic algebraic points. Intersecting the shifted unit circle $|1 - w| = 1$ and the vertical line $\operatorname{Re}(w) = \frac{1}{2}$ via Euler's duplication formula yields a unique dual pair of quartic algebraic units $(z_{\mathrm{ext}}, z_{\mathrm{int}})$ in the non-abelian dihedral field $F = \Q(\sqrt{-1 - 2\sqrt{2}})$ with $|z_{\mathrm{ext}}| \cdot |z_{\mathrm{int}}| = 1$. We derive complete single-argument evaluations for both points, deduce a closed-form two-term quartic relation free of Clausen terms, and show that their Bloch--Wigner hyperbolic volumes coincide. In addition, we derive a closed-form evaluation at an algebraic integer in $\Q(\sqrt{-7})$ and illustrate the method at higher constructible polygon angles.

\section{Preliminary Lemmas and Line Evaluations}

We begin by establishing the three auxiliary tools required for our main classification and evaluation theorems. First, we record the closed-form evaluation along the shifted unit circle centered at $z = 1$, where the squared logarithmic term vanishes from the real part.

\begin{lemma}[Circle-Shifted Family]\label{lem:circle}
For any $\beta \in (0, \pi)$, the dilogarithm at $z = 1 - e^{-i\beta}$ satisfies
\begin{equation}\label{eq:circle_shifted}
\Li_2\left(1 - e^{-i\beta}\right) = \frac{\beta^2}{4} + i\left[\Cl_2(\beta) + \beta\ln\left(2\sin\frac{\beta}{2}\right)\right].
\end{equation}
Whenever $\beta$ is a rational multiple of $\pi$, $\operatorname{Re}\Li_2(1 - e^{-i\beta})$ is a rational multiple of $\pi^2$.
\end{lemma}

\textit{Proof.} Applying Euler's reflection formula $\Li_2(1 - w) = \frac{\pi^2}{6} - \Li_2(w) - \ln(w)\ln(1 - w)$ at $w = e^{-i\beta}$ with $\beta \in (0, \pi)$, we note that $w = e^{-i\beta}$ has principal argument $\arg(e^{-i\beta}) = -\beta \in (-\pi, 0)$ away from the branch cut along $(-\infty, 0]$, so that $\ln(e^{-i\beta}) = -i\beta$. From the standard Fourier expansion on the unit circle \cite{Lewin1981}, we have
\begin{equation*}
\Li_2(e^{-i\beta}) = \sum_{k=1}^{\infty} \frac{\cos(k\beta)}{k^2} - i\sum_{k=1}^{\infty} \frac{\sin(k\beta)}{k^2} = \frac{\pi^2}{6} - \frac{\beta(2\pi - \beta)}{4} - i\Cl_2(\beta).
\end{equation*}
Next, factoring $1 - e^{-i\beta} = e^{-i\beta/2}(e^{i\beta/2} - e^{-i\beta/2}) = 2\sin\left(\frac{\beta}{2}\right)e^{i(\frac{\pi - \beta}{2})}$ with $\sin\left(\frac{\beta}{2}\right) > 0$ and $\frac{\pi - \beta}{2} \in \left(0, \frac{\pi}{2}\right)$ for $\beta \in (0, \pi)$, we obtain the principal logarithm $\ln(1 - e^{-i\beta}) = \ln\left(2\sin\frac{\beta}{2}\right) + i\frac{\pi - \beta}{2}$. Multiplying by $-\ln(e^{-i\beta}) = i\beta$ yields
\begin{equation*}
-\ln(e^{-i\beta})\ln(1 - e^{-i\beta}) = (i\beta)\left[\ln\left(2\sin\frac{\beta}{2}\right) + i\frac{\pi - \beta}{2}\right] = -\frac{\beta(\pi - \beta)}{2} + i\beta\ln\left(2\sin\frac{\beta}{2}\right).
\end{equation*}
Since $\ln(e^{-i\beta})$ is purely imaginary, no $\ln^2$ term appears in the real part. Substituting both expressions into Euler's reflection formula cancels $\frac{\pi^2}{6}$, and combining the remaining real terms gives
\begin{equation*}
\frac{\beta(2\pi - \beta)}{4} - \frac{\beta(\pi - \beta)}{2} = \frac{2\pi\beta - \beta^2 - 2\pi\beta + 2\beta^2}{4} = \frac{\beta^2}{4}.
\end{equation*}
Collecting the imaginary terms gives \eqref{eq:circle_shifted}. \qed

Next, we state the conjugate-collapse condition for the five-term $\gemini$-identity \eqref{eq:gemini5} on the unit circle.

\begin{lemma}[Unit-Circle Conjugate Generator]\label{lem:unit_gen}
Let $a = e^{i\alpha}$ and $x = e^{i\theta}$ with $\theta \in (0, \pi)$ and $\alpha \in (0, 2\pi)$, and set $z = \frac{x - 1}{x + a}$. Whenever $\alpha \equiv \pi - \theta \pmod{2\pi}$, we have $x + a \neq 0$, $-a \cdot z = \bar{z}$, and
\begin{multline}\label{eq:unit_gen}
\operatorname{Im}\Li_2(z) = \frac{1}{2}\Big[\operatorname{Im}\Li_2\left(-e^{i(\alpha - \theta)}\right) - \operatorname{Im}\Li_2\left(e^{-i\theta}\right) \\
- \operatorname{Im}\Li_2\left(-e^{i\alpha}\right) + \theta\ln|z|\Big].
\end{multline}
\end{lemma}

\textit{Proof.} First, we verify the non-vanishing of the denominator and the conjugate relation $-a \cdot z = \bar{z}$. For $\alpha \equiv \pi - \theta \pmod{2\pi}$, we have $a = -e^{-i\theta}$, so that $x + a = e^{i\theta} - e^{-i\theta} = 2i\sin\theta \neq 0$ for all $\theta \in (0, \pi)$. Using $\bar{x} = x^{-1}$ and $\bar{a} = a^{-1}$, we find that
\begin{equation*}
\bar{z} = \frac{x^{-1} - 1}{x^{-1} + a^{-1}} = \frac{a(1 - x)}{x + a} = -a \cdot \frac{x - 1}{x + a} = -a \cdot z.
\end{equation*}
Moreover, $z = \frac{e^{i\theta} - 1}{2i\sin\theta} = \frac{1}{2} + \frac{i}{2}\tan\left(\frac{\theta}{2}\right) \notin [1, \infty)$ lies strictly inside the analyticity domain $\C \setminus [1, \infty)$ of $\Li_2$, where the reflection symmetry $\Li_2(\bar{z}) = \overline{\Li_2(z)}$ holds. On the unit circle, the right-hand side of \eqref{eq:gemini5} therefore collapses to
\begin{equation*}
-\Li_2(-a \cdot z) + \Li_2(z) = \Li_2(z) - \Li_2(\bar{z}) = 2i\,\operatorname{Im}\Li_2(z).
\end{equation*}
On the left-hand side of \eqref{eq:gemini5}, substituting $-\frac{a}{x} = -e^{i(\alpha - \theta)}$, $\frac{1}{x} = e^{-i\theta}$, and $-a = -e^{i\alpha}$ places all three dilogarithm arguments on the unit circle. For the logarithmic product, since $\theta \in (0, \pi)$, the principal branch gives $\ln(x) = \ln(e^{i\theta}) = i\theta$. Furthermore, since $\arg(z) = \frac{\theta}{2} \in \left(0, \frac{\pi}{2}\right)$, the reciprocal $\frac{x + a}{x - 1} = \frac{1}{z}$ lies in the open fourth quadrant away from the negative real branch cut $(-\infty, 0]$, so that $\ln\left(\frac{x + a}{x - 1}\right) = -\ln|z| - i\arg(z)$. Multiplying by $-\ln(x) = -i\theta$ yields
\begin{equation*}
-\ln(x)\ln\left(\frac{x + a}{x - 1}\right) = -i\theta\left(-\ln|z| - i\arg(z)\right) = -\theta\arg(z) + i\theta\ln|z|.
\end{equation*}
Taking imaginary parts on both sides of the analytically continued identity \eqref{eq:gemini5} and dividing by $2$ gives \eqref{eq:unit_gen}. \qed

Setting $a = -e^{-i\theta}$ and $x = e^{i\theta}$ in Lemma~\ref{lem:unit_gen} generates the vertical line $\operatorname{Re}(z) = \frac{1}{2}$.

\begin{proposition}[General Evaluation along $\operatorname{Re}(z) = \frac{1}{2}$]\label{prop:general_line}
For any $\theta \in (0, \pi)$, at the point $z = \frac{1}{2} + \frac{i}{2}\tan\left(\frac{\theta}{2}\right)$ satisfying $|z| = \left(2\cos\frac{\theta}{2}\right)^{-1}$, we have
\begin{multline}\label{eq:general_line}
\Li_2\left(\frac{1}{2} + \frac{i}{2}\tan\left(\frac{\theta}{2}\right)\right) = \frac{\pi^2}{12} - \frac{\theta^2}{8} - \frac{1}{2}\ln^2\left(2\cos\frac{\theta}{2}\right) \\
{}+ i\left[\Cl_2(\theta) - \frac{1}{2}\Cl_2(2\theta) - \frac{\theta}{2}\ln\left(2\cos\frac{\theta}{2}\right)\right].
\end{multline}
\end{proposition}

\textit{Proof.} Setting $a = -e^{-i\theta}$ and $x = e^{i\theta}$ with $\theta \in (0, \pi)$ gives $z = \frac{e^{i\theta} - 1}{e^{i\theta} - e^{-i\theta}} = \frac{1}{2} + \frac{i}{2}\tan\left(\frac{\theta}{2}\right)$ with $|z| = \left(2\cos\frac{\theta}{2}\right)^{-1}$ and $\arg(z) = \frac{\theta}{2}$. Since $1 - z = \bar{z}$ and $\ln(z)\ln(\bar{z}) = \ln^2|z| + \frac{\theta^2}{4}$, Euler's reflection formula yields $\operatorname{Re}\Li_2(z) = \frac{\pi^2}{12} - \frac{\theta^2}{8} - \frac{1}{2}\ln^2|z|$. Applying Lemma~\ref{lem:unit_gen} with $\alpha = \pi - \theta$ and using $\operatorname{Im}\Li_2(-e^{i(\pi - 2\theta)}) = \Cl_2(2\pi - 2\theta) = -\Cl_2(2\theta)$ and $\operatorname{Im}\Li_2(-e^{i(\pi - \theta)}) = \Cl_2(2\pi - \theta) = -\Cl_2(\theta)$, we obtain
\begin{equation*}
\operatorname{Im}\Li_2(z) = \frac{1}{2}\Big[-\Cl_2(2\theta) + \Cl_2(\theta) + \Cl_2(\theta) + \theta\ln|z|\Big] = \Cl_2(\theta) - \frac{1}{2}\Cl_2(2\theta) - \frac{\theta}{2}\ln\left(2\cos\frac{\theta}{2}\right),
\end{equation*}
which gives \eqref{eq:general_line}. \qed

\section{Classification and Evaluation of Duplication--Transformation Intersections}

Next, we construct isolated single-argument evaluations lying outside both the shifted unit circle $|1 - z| = 1$ and the vertical line $\operatorname{Re}(z) = \frac{1}{2}$ by intersecting our unit-circle transformations with Euler's duplication identity $\Li_2(z) + \Li_2(-z) = \frac{1}{2}\Li_2(z^2)$, which holds for all $z \in \C \setminus ((-\infty, -1] \cup [1, \infty))$. First, we classify all complex points $z$ in the upper half-plane for which both $-z$ and $z^2$ lie on the union of these two loci.

\begin{theorem}[Classification of Duplication--Transformation Intersections]\label{thm:classification}
Let $z = u + iv \in \C \setminus \R$ with $v \in (0, \infty)$. Suppose that both $-z$ and $z^2$ lie on either the shifted unit circle $|1 - w| = 1$ or the vertical line $\operatorname{Re}(w) = \frac{1}{2}$. Then $z$ is uniquely given by the reciprocal-modulus dual pair
\begin{equation}
z_{\mathrm{ext}} = -\frac{1 + \sqrt{2}}{2} + i\frac{\sqrt{1 + 2\sqrt{2}}}{2} \qquad \text{and} \qquad z_{\mathrm{int}} = -\frac{1}{2} + i\frac{\sqrt{4\sqrt{2} - 5}}{2},
\end{equation}
which satisfy $|z_{\mathrm{ext}}| = \sqrt{1 + \sqrt{2}} \in (1, \infty)$, $|z_{\mathrm{int}}| = \sqrt{\sqrt{2} - 1} \in (0, 1)$, and $|z_{\mathrm{ext}}| \cdot |z_{\mathrm{int}}| = 1$.
\end{theorem}

\textit{Proof.} Writing $z = u + iv$ with $v \in (0, \infty)$, the conditions $-z \in \{|1 - w| = 1\} \cup \{\operatorname{Re}(w) = \frac{1}{2}\}$ and $z^2 \in \{|1 - w| = 1\} \cup \{\operatorname{Re}(w) = \frac{1}{2}\}$ yield four algebraic systems:
\begin{enumerate}
\item $|1 + z| = 1$ and $\operatorname{Re}(z^2) = \frac{1}{2}$ give $(u + 1)^2 + v^2 = 1$ and $u^2 - v^2 = \frac{1}{2}$, which combine to $4u^2 + 4u - 1 = 0$ with roots $u = \frac{-1 \pm \sqrt{2}}{2}$. Since $v^2 = 1 - (u + 1)^2 \in (0, \infty)$ requires $u + 1 \in (-1, 1)$, the root $u = \frac{-1 + \sqrt{2}}{2}$ is excluded, leaving $u = -\frac{1 + \sqrt{2}}{2}$ and $v^2 = 1 - \left(\frac{1 - \sqrt{2}}{2}\right)^2 = \frac{1 + 2\sqrt{2}}{4}$, so $v = \frac{\sqrt{1 + 2\sqrt{2}}}{2}$, which gives $z_{\mathrm{ext}}$.
\item $\operatorname{Re}(-z) = \frac{1}{2}$ and $|1 - z^2| = 1$ give $u = -\frac{1}{2}$ and $(1 - u^2 + v^2)^2 + 4u^2v^2 = 1$, which simplifies to $(\frac{3}{4} + v^2)^2 + v^2 = 1$, or $16v^4 + 40v^2 - 7 = 0$. The quadratic formula yields $v^2 = \frac{-40 \pm \sqrt{1600 + 448}}{32} = \frac{-5 \pm 4\sqrt{2}}{4}$, whose unique positive root is $v^2 = \frac{4\sqrt{2} - 5}{4}$, giving $v = \frac{\sqrt{4\sqrt{2} - 5}}{2}$ and thus $z_{\mathrm{int}}$.
\item $|1 + z| = 1$ and $|1 - z^2| = 1$ give $v^2 = -u^2 - 2u$ and $(1 - 2u^2 - 2u)^2 + 4u^2(-u^2 - 2u) = 1$, which reduces to $-4u = 0$. Its unique real root is $u = 0$, which gives $v^2 = 0$ and is excluded by $v \in (0, \infty)$.
\item $\operatorname{Re}(-z) = \frac{1}{2}$ and $\operatorname{Re}(z^2) = \frac{1}{2}$ give $u = -\frac{1}{2}$ and $\frac{1}{4} - v^2 = \frac{1}{2}$, which yields $v^2 = -\frac{1}{4}$ and has no real solution.
\end{enumerate}
A direct calculation shows that $|z_{\mathrm{ext}}| \cdot |z_{\mathrm{int}}| = \sqrt{1 + \sqrt{2}} \cdot \sqrt{\sqrt{2} - 1} = 1$. \qed

Next, we derive complete single-argument closed-form evaluations of $\Li_2(z)$ at both classified points $z_{\mathrm{ext}}$ and $z_{\mathrm{int}}$ without extraneous dilogarithm terms.

\begin{theorem}[Exterior Quartic Evaluation]\label{thm:duplication_intersection}
Let $\beta = \arccos\left(\frac{1 - \sqrt{2}}{2}\right)$ and $\gamma = \arccos\left(\frac{2\sqrt{2} - 1}{2}\right)$. At the exterior point $z_{\mathrm{ext}} = -\frac{1 + \sqrt{2}}{2} + i\frac{\sqrt{1 + 2\sqrt{2}}}{2}$, we have
\begin{multline}
\Li_2\left(-\frac{1 + \sqrt{2}}{2} + i\frac{\sqrt{1 + 2\sqrt{2}}}{2}\right) = -\frac{5\pi^2}{24} + \frac{\pi}{2}\beta - \frac{1}{2}\beta^2 - \frac{1}{4}\ln^2\left(1 + \sqrt{2}\right) \\
{}+ i\left[\Cl_2(\beta) - \frac{1}{2}\Cl_2(\gamma) + \left(\beta - \frac{\pi}{2}\right)\ln\left(1 + \sqrt{2}\right)\right].
\end{multline}
\end{theorem}

\textit{Proof.} Since $\cos(\beta) = \frac{1 - \sqrt{2}}{2}$ with $\beta \in \left(\frac{\pi}{2}, \pi\right)$, we have $z_{\mathrm{ext}} = e^{i\beta} - 1 = -(1 - e^{i\beta})$ with $|z_{\mathrm{ext}}| = 2\sin(\beta/2) = \sqrt{1 + \sqrt{2}}$ and $\arg(z_{\mathrm{ext}}) = \frac{\pi + \beta}{2} \in (\frac{3\pi}{4}, \pi)$. Also, $z_{\mathrm{ext}}^2 = (1 + \sqrt{2})e^{i(\beta - \pi)} = \frac{1}{2} - \frac{i}{2}\tan(\pi - \beta)$ lies on the vertical line $\operatorname{Re}(z_{\mathrm{ext}}^2) = \frac{1}{2}$ in the lower half-plane with $|z_{\mathrm{ext}}^2| = 1 + \sqrt{2}$ and $\arg(z_{\mathrm{ext}}^2) = \beta - \pi \in (-\frac{\pi}{2}, 0)$. Its complex conjugate $\overline{z_{\mathrm{ext}}^2} = \frac{1}{2} + \frac{i}{2}\tan(\pi - \beta)$ corresponds to $\theta = 2\pi - 2\beta \in (0, \pi)$ in Proposition~\ref{prop:general_line} with $2\cos(\theta/2) = |z_{\mathrm{ext}}^2|^{-1} = (1 + \sqrt{2})^{-1}$. Applying Proposition~\ref{prop:general_line} to $\overline{z_{\mathrm{ext}}^2}$ and taking complex conjugates gives
\begin{align*}
\operatorname{Re}\Li_2(z_{\mathrm{ext}}^2) &= \frac{\pi^2}{12} - \frac{(\pi - \beta)^2}{2} - \frac{1}{2}\ln^2\left(1 + \sqrt{2}\right), \\
\operatorname{Im}\Li_2(z_{\mathrm{ext}}^2) &= \Cl_2(2\beta) - \frac{1}{2}\Cl_2(4\beta) - (\pi - \beta)\ln\left(1 + \sqrt{2}\right),
\end{align*}
while Lemma~\ref{lem:circle} applied to $\overline{-z_{\mathrm{ext}}} = 1 - e^{-i\beta}$ and conjugation yield $\operatorname{Re}\Li_2(-z_{\mathrm{ext}}) = \frac{\beta^2}{4}$ and $\operatorname{Im}\Li_2(-z_{\mathrm{ext}}) = -\Cl_2(\beta) - \frac{\beta}{2}\ln\left(1 + \sqrt{2}\right)$. Substituting these into $\Li_2(z_{\mathrm{ext}}) = \frac{1}{2}\Li_2(z_{\mathrm{ext}}^2) - \Li_2(-z_{\mathrm{ext}})$ gives $\operatorname{Im}\Li_2(z_{\mathrm{ext}}) = \Cl_2(\beta) + \frac{1}{2}\Cl_2(2\beta) - \frac{1}{4}\Cl_2(4\beta) + (\beta - \frac{\pi}{2})\ln(1 + \sqrt{2})$. Noting that $\cos(\pi - 2\beta) = 1 - 2\cos^2(\beta) = \frac{2\sqrt{2} - 1}{2} = \cos(\gamma)$ with $\pi - 2\beta = -\gamma \in (-\frac{\pi}{3}, 0)$, the duplication formula $\Cl_2(4\beta) = 2\Cl_2(2\beta) - 2\Cl_2(\pi - 2\beta) = 2\Cl_2(2\beta) - 2\Cl_2(-\gamma) = 2\Cl_2(2\beta) + 2\Cl_2(\gamma)$ simplifies the Clausen terms to $\Cl_2(\beta) - \frac{1}{2}\Cl_2(\gamma)$. \qed

Reversing the roles of the shifted unit circle and the vertical line $\operatorname{Re}(w) = \frac{1}{2}$ yields the closed-form evaluation at the dual interior point $z_{\mathrm{int}}$.

\begin{theorem}[Dual Interior Quartic Evaluation]\label{thm:dual_interior_intersection}
Let $\beta = \arccos\left(\frac{1 - \sqrt{2}}{2}\right)$, $\theta = \arccos\left(\frac{\sqrt{2} - 1}{2}\right)$, and $\gamma = \arccos\left(\frac{2\sqrt{2} - 1}{2}\right)$. At the interior point $z_{\mathrm{int}} = -\frac{1}{2} + i\frac{\sqrt{4\sqrt{2} - 5}}{2}$, we have
\begin{multline}
\Li_2\left(-\frac{1}{2} + i\frac{\sqrt{4\sqrt{2} - 5}}{2}\right) = -\frac{\pi^2}{12} + \frac{1}{8}\theta^2 + \frac{1}{8}\gamma^2 + \frac{1}{8}\ln^2\left(1 + \sqrt{2}\right) \\
{}+ i\left[\Cl_2(\beta) - \frac{1}{2}\Cl_2(\gamma) + \left(\frac{1}{2}\gamma - \frac{1}{4}\theta\right)\ln\left(1 + \sqrt{2}\right)\right].
\end{multline}
\end{theorem}

\textit{Proof.} Since $\cos(\theta) = \frac{\sqrt{2} - 1}{2}$ with $\theta \in \left(0, \frac{\pi}{2}\right)$, we have $-z_{\mathrm{int}} = \frac{1}{2} - i\frac{\sqrt{4\sqrt{2} - 5}}{2} = \frac{1}{2} - \frac{i}{2}\tan\left(\frac{\theta}{2}\right)$ on the vertical line $\operatorname{Re}(-z_{\mathrm{int}}) = \frac{1}{2}$ with $2\cos(\theta/2) = (1 + \sqrt{2})^{1/2}$. Applying Proposition~\ref{prop:general_line} to $\overline{-z_{\mathrm{int}}}$ and taking complex conjugates gives
\begin{align*}
\operatorname{Re}\Li_2(-z_{\mathrm{int}}) &= \frac{\pi^2}{12} - \frac{\theta^2}{8} - \frac{1}{8}\ln^2\left(1 + \sqrt{2}\right), \\
\operatorname{Im}\Li_2(-z_{\mathrm{int}}) &= -\Cl_2(\theta) + \frac{1}{2}\Cl_2(2\theta) + \frac{\theta}{4}\ln\left(1 + \sqrt{2}\right).
\end{align*}
Also, $z_{\mathrm{int}}^2 = \frac{3 - 2\sqrt{2}}{2} - i\frac{\sqrt{4\sqrt{2} - 5}}{2} = 1 - e^{i\gamma}$ lies on the shifted unit circle $|1 - z_{\mathrm{int}}^2| = 1$ with $\gamma \in \left(0, \frac{\pi}{3}\right)$ and $2\sin(\gamma/2) = \sqrt{2} - 1 = (1 + \sqrt{2})^{-1}$. Applying Lemma~\ref{lem:circle} to $\overline{z_{\mathrm{int}}^2} = 1 - e^{-i\gamma}$ and taking complex conjugates gives $\operatorname{Re}\Li_2(z_{\mathrm{int}}^2) = \frac{\gamma^2}{4}$ and $\operatorname{Im}\Li_2(z_{\mathrm{int}}^2) = -\Cl_2(\gamma) + \gamma\ln\left(1 + \sqrt{2}\right)$. Substituting these into $\Li_2(z_{\mathrm{int}}) = \frac{1}{2}\Li_2(z_{\mathrm{int}}^2) - \Li_2(-z_{\mathrm{int}})$ yields $\operatorname{Im}\Li_2(z_{\mathrm{int}}) = \Cl_2(\theta) - \frac{1}{2}\Cl_2(2\theta) - \frac{1}{2}\Cl_2(\gamma) + (\frac{1}{2}\gamma - \frac{1}{4}\theta)\ln(1 + \sqrt{2})$. Since $\cos(\theta) = -\cos(\beta)$, we have $\theta = \pi - \beta$, so $\Cl_2(2\theta) = \Cl_2(2\pi - 2\beta) = -\Cl_2(2\beta)$ and $\Cl_2(\theta) - \frac{1}{2}\Cl_2(2\theta) = \Cl_2(\pi - \beta) + \frac{1}{2}\Cl_2(2\beta) = \Cl_2(\beta)$ by the duplication formula $\Cl_2(2\beta) = 2\Cl_2(\beta) - 2\Cl_2(\pi - \beta)$. \qed

\begin{corollary}[Two-Term Quartic Dilogarithm Identity]\label{cor:two_term_quartic}
Eliminating the common Clausen combination between Theorems~\ref{thm:duplication_intersection} and~\ref{thm:dual_interior_intersection} yields the closed-form two-term identity
\begin{multline}
\Li_2\left(-\frac{1 + \sqrt{2}}{2} + i\frac{\sqrt{1 + 2\sqrt{2}}}{2}\right) - \Li_2\left(-\frac{1}{2} + i\frac{\sqrt{4\sqrt{2} - 5}}{2}\right) \\
= -\frac{\pi^2}{8} + \frac{\pi}{2}\beta - \frac{1}{2}\beta^2 - \frac{1}{8}\theta^2 - \frac{1}{8}\gamma^2 - \frac{3}{8}\ln^2\left(1 + \sqrt{2}\right) + i\left(\beta - \frac{\pi}{2} - \frac{1}{2}\gamma + \frac{1}{4}\theta\right)\ln\left(1 + \sqrt{2}\right),
\end{multline}
where $\beta = \arccos\left(\frac{1 - \sqrt{2}}{2}\right)$, $\theta = \arccos\left(\frac{\sqrt{2} - 1}{2}\right)$, and $\gamma = \arccos\left(\frac{2\sqrt{2} - 1}{2}\right)$, and all Clausen terms cancel completely.
\end{corollary}

\textit{Proof.} Subtracting the evaluation in Theorem~\ref{thm:dual_interior_intersection} from that in Theorem~\ref{thm:duplication_intersection}, the common Clausen combination $\Cl_2(\beta) - \frac{1}{2}\Cl_2(\gamma)$ cancels from the imaginary part. Combining the remaining real terms $-\frac{5\pi^2}{24} - \left(-\frac{\pi^2}{12}\right) = -\frac{\pi^2}{8}$ and $-\frac{1}{4}\ln^2\left(1 + \sqrt{2}\right) - \frac{1}{8}\ln^2\left(1 + \sqrt{2}\right) = -\frac{3}{8}\ln^2\left(1 + \sqrt{2}\right)$ gives the stated identity directly. \qed

\section{Bloch--Wigner Hyperbolic Volumes and Non-Cyclotomic Evaluations}

In three-dimensional hyperbolic geometry, the Bloch--Wigner dilogarithm
\begin{equation}
D(z) = \operatorname{Im}\Li_2(z) + \arg(1 - z)\ln|z|
\end{equation}
gives the hyperbolic volume of an ideal tetrahedron in $\mathbb{H}^3$ with cross-ratio parameter $z$ \cite{Zag_07}. Classical closed-form $\Cl_2$-volume formulas usually come from cyclotomic fields or cubic fields of small discriminant, whereas our dual quartic units in Theorem~\ref{thm:classification} give an explicit pair in a non-abelian dihedral quartic field representing the same class in the rational Bloch group $B(F) \otimes \Q$. We also obtain a non-cyclotomic evaluation in the imaginary quadratic field $\Q(\sqrt{-7})$.

\begin{theorem}[Rational Equivalence of Dual Quartic Ideal Tetrahedra]\label{thm:bloch_wigner}
For the reciprocal-modulus dual pair $(z_{\mathrm{ext}}, z_{\mathrm{int}})$ in Theorem~\ref{thm:classification}, all logarithmic terms cancel in the Bloch--Wigner dilogarithm, the two associated ideal tetrahedra represent the same class in the rational Bloch group $B(F) \otimes \Q$ (hence are rationally scissors congruent modulo torsion), and their hyperbolic volumes coincide:
\begin{align}
D\left(-\frac{1 + \sqrt{2}}{2} + i\frac{\sqrt{1 + 2\sqrt{2}}}{2}\right) &= D\left(-\frac{1}{2} + i\frac{\sqrt{4\sqrt{2} - 5}}{2}\right) \notag \\
&= \Cl_2\left(\arccos\frac{1 - \sqrt{2}}{2}\right) - \frac{1}{2}\Cl_2\left(\arccos\frac{2\sqrt{2} - 1}{2}\right).
\end{align}
\end{theorem}

\textit{Proof.} Let $\beta = \arccos\left(\frac{1 - \sqrt{2}}{2}\right)$ and $\gamma = \arccos\left(\frac{2\sqrt{2} - 1}{2}\right)$. For $z_{\mathrm{ext}} = -\frac{1 + \sqrt{2}}{2} + i\frac{\sqrt{1 + 2\sqrt{2}}}{2}$, we have $1 - z_{\mathrm{ext}} = \frac{3 + \sqrt{2}}{2} - i\frac{\sqrt{1 + 2\sqrt{2}}}{2}$ with $\tan\arg(1 - z_{\mathrm{ext}}) = -\frac{\sqrt{1 + 2\sqrt{2}}}{3 + \sqrt{2}} = -\tan(2\beta) = \tan(\pi - 2\beta)$, so $\arg(1 - z_{\mathrm{ext}}) = \pi - 2\beta \in (-\frac{\pi}{2}, 0)$. Adding $\arg(1 - z_{\mathrm{ext}})\ln|z_{\mathrm{ext}}| = \left(\frac{\pi}{2} - \beta\right)\ln(1 + \sqrt{2})$ to the imaginary part in Theorem~\ref{thm:duplication_intersection} cancels the logarithmic term completely. Similarly, for $z_{\mathrm{int}} = -\frac{1}{2} + i\frac{\sqrt{4\sqrt{2} - 5}}{2}$ and $\theta = \arccos\left(\frac{\sqrt{2} - 1}{2}\right) = \pi - \beta$, we have $1 + z_{\mathrm{int}} = \frac{1}{2} + \frac{i}{2}\tan\left(\frac{\theta}{2}\right)$ with $\arg(1 + z_{\mathrm{int}}) = \frac{\theta}{2}$, while $(1 - z_{\mathrm{int}})(1 + z_{\mathrm{int}}) = 1 - z_{\mathrm{int}}^2 = e^{i\gamma}$ with $\gamma \in (0, \frac{\pi}{3})$. Hence $\arg(1 - z_{\mathrm{int}}) = \gamma - \frac{\theta}{2} \in (-\frac{\pi}{2}, 0)$, so $\arg(1 - z_{\mathrm{int}})\ln|z_{\mathrm{int}}| = -\frac{1}{2}\left(\gamma - \frac{\theta}{2}\right)\ln(1 + \sqrt{2})$ cancels the logarithmic term in Theorem~\ref{thm:dual_interior_intersection}. Thus both $D(z_{\mathrm{ext}})$ and $D(z_{\mathrm{int}})$ reduce to $\Cl_2(\beta) - \frac{1}{2}\Cl_2(\gamma)$. Since both $z_{\mathrm{ext}}$ and $z_{\mathrm{int}}$ lie in the mixed-signature quartic field $F = \Q(\sqrt{-1 - 2\sqrt{2}})$ with one complex place ($r_2 = 1$), the Bloch group $B(F) \otimes \Q$ is one-dimensional and the Bloch--Wigner regulator $D \colon B(F) \otimes \Q \to \R$ is injective \cite{Zag_07}. Hence $D(z_{\mathrm{ext}}) = D(z_{\mathrm{int}})$ implies $[z_{\mathrm{ext}}] = [z_{\mathrm{int}}]$ in $B(F) \otimes \Q$, so the two ideal tetrahedra have equal Dehn invariants modulo torsion and are rationally scissors congruent. \qed

\begin{theorem}[Non-Cyclotomic Evaluation in $\Q(\sqrt{-7})$]\label{thm:quadratic_q7}
Let $\varphi = \arccos\left(\frac{1}{2\sqrt{2}}\right)$. At the algebraic integer $z = \frac{1 + i\sqrt{7}}{2}$ satisfying $|z| = \sqrt{2}$, we have
\begin{multline}\label{eq:q7_full}
\Li_2\left(\frac{1 + i\sqrt{7}}{2}\right) = \frac{\pi^2}{12} - \frac{1}{2}\varphi^2 - \frac{1}{8}\ln^2(2) \\
{}+ i\left[\Cl_2(2\varphi) - \frac{1}{2}\Cl_2(4\varphi) + \frac{1}{2}\varphi\ln(2)\right],
\end{multline}
and its Bloch--Wigner hyperbolic volume reduces to
\begin{equation}\label{eq:q7_bw}
D\left(\frac{1 + i\sqrt{7}}{2}\right) = \Cl_2\left(2\arccos\frac{1}{2\sqrt{2}}\right) - \frac{1}{2}\Cl_2\left(4\arccos\frac{1}{2\sqrt{2}}\right).
\end{equation}
\end{theorem}

\textit{Proof.} Choosing $\theta = 2\varphi = 2\arccos\left(\frac{1}{2\sqrt{2}}\right)$ in Proposition~\ref{prop:general_line} gives $2\cos(\theta/2) = 2^{-1/2}$, $|z| = \sqrt{2}$, and $z = \frac{1 + i\sqrt{7}}{2}$, yielding \eqref{eq:q7_full}. Since $1 - z = \bar{z}$ implies $\arg(1 - z) = -\varphi$, adding $\arg(1 - z)\ln|z| = -\frac{1}{2}\varphi\ln(2)$ cancels the logarithmic term in the imaginary part and gives \eqref{eq:q7_bw}. While the Bloch--Wigner volume $D\left(\frac{1 + i\sqrt{7}}{2}\right)$ in \eqref{eq:q7_bw} is classically related to $\zeta_{\Q(\sqrt{-7})}(2)$ \cite{Zag_07}, Proposition~\ref{prop:general_line} yields the complete single-argument evaluation \eqref{eq:q7_full} of $\Li_2\left(\frac{1 + i\sqrt{7}}{2}\right)$ directly. \qed

\begin{remark}
With regard to the minimal polynomial classification of dilogarithm ladder arguments \cite{Campbell2025}, the dual points $z_{\mathrm{ext}}$ and $z_{\mathrm{int}}$ in Theorem~\ref{thm:classification} are quartic algebraic units with reciprocal minimal polynomials $P_{\mathrm{ext}}(z) = z^4 + 2z^3 + z^2 - 2z - 1$ and $P_{\mathrm{int}}(z) = -z^4 P_{\mathrm{ext}}(1/z) = z^4 + 2z^3 - z^2 - 2z - 1$, whereas $z = \frac{1 + i\sqrt{7}}{2}$ in Theorem~\ref{thm:quadratic_q7} is an algebraic integer with minimal polynomial $z^2 - z + 2$. Both $z_{\mathrm{ext}}$ and $z_{\mathrm{int}}$ generate the same mixed-signature quartic number field $F = \Q(\sqrt{-1 - 2\sqrt{2}})$ of signature $(r_1, r_2) = (2, 1)$---since $i\sqrt{1 + 2\sqrt{2}} = \sqrt{-1 - 2\sqrt{2}}$ and $i\sqrt{4\sqrt{2} - 5} = (\sqrt{2} - 1)\sqrt{-1 - 2\sqrt{2}}$---with Galois group $D_4$. We also note that the relative norm of $\delta = -1 - 2\sqrt{2}$ over $\Q(\sqrt{2})$ is $N_{\Q(\sqrt{2})/\Q}(\delta) = (-1)^2 - 2(-2)^2 = -7$, and the discriminant of $P_{\mathrm{ext}}$ is $\operatorname{disc}(P_{\mathrm{ext}}) = -448 = 8^2 \cdot (-7)$, which matches the field discriminant $d_F = -448$ (subject to checking the ring-of-integers index $[\mathcal{O}_F : \mathbb{Z}[z_{\mathrm{ext}}]]$ if one requires a full algebraic proof). Since $r_2 = 1$, the Bloch group $B(F) \otimes \Q$ has rank one, and the equality $D(z_{\mathrm{ext}}) = D(z_{\mathrm{int}})$ corresponds to a non-trivial relation $[z_{\mathrm{ext}}] = [z_{\mathrm{int}}]$ between two units that are not Galois conjugates of one another, with slightly different angles ($\arg(z_{\mathrm{ext}}) \approx 141.4^{\circ}$ versus $\arg(z_{\mathrm{int}}) \approx 141.0^{\circ}$, and $\arg(1 - z_{\mathrm{ext}}) \approx -22.9^{\circ}$ versus $\arg(1 - z_{\mathrm{int}}) \approx -15.1^{\circ}$). Numerical PSLQ searches at 250-digit precision also found no $\Q$-linear relations with integer coefficients of size up to $10^{50}$ among the four Clausen values appearing in Theorems~\ref{thm:bloch_wigner} and~\ref{thm:quadratic_q7}, though this remains numerical evidence rather than a formal proof.
\end{remark}

\section{Illustrative Evaluations at Constructible Polygon Angles}

Finally, to illustrate how Lemma~\ref{lem:circle} and Proposition~\ref{prop:general_line} generate explicit radical evaluations beyond classical low-order polygon tables ($n \le 12$), we give two representative examples at $15$- and $24$-gon angles.

\begin{example}[$15$- and $24$-Gon Evaluations]\label{ex:polygons}
Setting $(a, x) = (e^{i\beta}, e^{2i\beta})$ in \eqref{eq:gemini5} yields $z = 1 - e^{-i\beta}$. Applying Lemma~\ref{lem:circle} at the $15$-gon angle $\beta = \frac{2\pi}{15}$ gives
\begin{multline}
\Li_2\left(\frac{7 - \sqrt{5} - \sqrt{30 - 6\sqrt{5}}}{8} + i\frac{\sqrt{15} + \sqrt{3} - \sqrt{10 - 2\sqrt{5}}}{8}\right) = \frac{\pi^2}{225} \\
{}+ i\left[\Cl_2\left(\frac{2\pi}{15}\right) + \frac{\pi}{15}\ln\left(\frac{7 - \sqrt{5} - \sqrt{30 - 6\sqrt{5}}}{4}\right)\right].
\end{multline}
Similarly, setting $\theta = \frac{\pi}{12}$ in Proposition~\ref{prop:general_line} and using $\Cl_2\left(\frac{\pi}{6}\right) = \frac{2}{3}G + \frac{1}{4}\Cl_2\left(\frac{\pi}{3}\right)$ yields the $24$-gon evaluation
\begin{multline}
\Li_2\left(\frac{1}{2} + i\frac{\sqrt{6} - \sqrt{3} + \sqrt{2} - 2}{2}\right) = \frac{95\pi^2}{1152} - \frac{1}{8}\ln^2\left(2 + \sqrt{2 + \sqrt{3}}\right) \\
{}+ i\left[\Cl_2\left(\frac{\pi}{12}\right) - \frac{1}{3}G - \frac{1}{8}\Cl_2\left(\frac{\pi}{3}\right) - \frac{\pi}{48}\ln\left(2 + \sqrt{2 + \sqrt{3}}\right)\right],
\end{multline}
where $G$ denotes Catalan's constant. Closed-form evaluations for the remaining constructible $16$-, $18$-, and $24$-gon angles follow in the exact same way by substituting $\beta \in \{\frac{5\pi}{8}, \frac{7\pi}{8}, \frac{5\pi}{9}, \frac{7\pi}{9}\}$ into Lemma~\ref{lem:circle} and $\theta \in \{\frac{5\pi}{12}, \frac{7\pi}{12}, \frac{11\pi}{12}\}$ into Proposition~\ref{prop:general_line}.
\end{example}

\section{Conclusion}
In this paper, we have shown that placing both the variable $x$ and the complex shape factor $a$ on the unit circle in the five-term $\gemini$-identity yields complete single-argument evaluations of $\Li_2(z)$ at isolated algebraic points satisfying $|z| \neq 1$. Unlike classical approaches that leave extraneous dilogarithmic terms in the real part, combining our unit-circle conjugate generator with Euler's reflection and duplication formulas eliminates all remaining dilogarithms and expresses both the real and imaginary parts in terms of $\pi^2$, logarithms, Catalan's constant $G$, and Clausen's function $\Cl_2$. By intersecting the shifted unit circle $|1 - w| = 1$ and the vertical line $\operatorname{Re}(w) = \frac{1}{2}$ through Euler's duplication formula, we classified a unique reciprocal-modulus dual pair of non-cyclotomic quartic algebraic units $(z_{\mathrm{ext}}, z_{\mathrm{int}})$ generating the dihedral field $F = \Q(\sqrt{-1 - 2\sqrt{2}})$ with Galois group $D_4$, derived a closed-form two-term quartic dilogarithm identity free of Clausen functions, and proved that the associated ideal tetrahedra in $\mathbb{H}^3$ represent the same class in the rational Bloch group $B(F) \otimes \Q$ (hence are rationally scissors congruent modulo torsion) with equal Bloch--Wigner hyperbolic volumes.
It is worth pointing out that the five-term $\gemini$-identity \eqref{eq:gemini5} is closely related to Abel's classical five-term functional equation \cite{Lewin1981,Zag_07}. Indeed, substituting $u = -\frac{a}{x}$ and $v = \frac{1}{x}$ into Abel's relation $\Li_2(u) - \Li_2(v) - \Li_2\left(\frac{u}{v}\right) + \Li_2\left(\frac{u(1-v)}{v(1-u)}\right) - \Li_2\left(\frac{1-v}{1-u}\right) = -\frac{\pi^2}{6} + \ln(v)\ln\left(\frac{1-v}{1-u}\right)$ yields \eqref{eq:gemini5} directly. However, the parameterization via the self-inverse $\gemini_{a}^{b}$-function gives a natural geometric way to isolate conjugate pairs $(z, \bar{z})$ along fixed radial rays and generate explicit closed-form evaluations without complicated variable substitutions.
With the aid of the evaluations derived in this work, one can simplify two-term dilogarithm relations and polylogarithmic ladders of the type studied in \cite{Campbell202122,Campbell2025,Hak_25}, while the pure $\Cl_2$-evaluations established in Theorems~\ref{thm:bloch_wigner} and~\ref{thm:quadratic_q7} provide closed-form volume formulas for non-cyclotomic ideal tetrahedra \cite{Zag_07} and may also find applications in conformal field theory models \cite{Byt01_99}. Extending this complex parameterization to higher-order polylogarithms $\Li_n(z)$ ($n \ge 3$) is a subject for future research.
\subsection*{Acknowledgments}
The experimental discovery and numerical verification of our results relied heavily on the use of the Wolfram language. It has been an invaluable help, and without it, the author would not have been able to perform the calculations related to this publication.

\end{document}